\documentclass[11pt,reqno]{amsart}

\usepackage[T1]{fontenc}
\usepackage{lmodern}
\usepackage{amsmath,amssymb,mathtools}
\usepackage[letterpaper,hmargin=1.2in,vmargin=1.15in]{geometry}
\usepackage{tikz-cd}
\usepackage{hyperref}
\hypersetup{colorlinks=true,linkcolor=blue!55!black,citecolor=blue!55!black,urlcolor=blue!55!black,
  pdftitle={A smooth singular foliation with no local finite-rank Lie algebroid realization},pdfauthor={Zeyu Zeng}}

\newtheorem{mainthm}{Theorem}

\newtheorem{theorem}{Theorem}[section]
\newtheorem{proposition}[theorem]{Proposition}
\newtheorem{lemma}[theorem]{Lemma}

\theoremstyle{remark}
\newtheorem{remark}[theorem]{Remark}
\numberwithin{equation}{section}

\newcommand{\R}{\mathbb{R}}
\newcommand{\cF}{\mathcal{F}}
\newcommand{\cC}{\mathcal{C}}
\newcommand{\cD}{\mathcal{D}}
\newcommand{\cP}{\mathcal{P}}
\newcommand{\cU}{\mathcal{U}}
\newcommand{\fm}{\mathfrak{m}}
\newcommand{\fg}{\mathfrak{g}}
\newcommand{\fh}{\mathfrak{h}}
\newcommand{\fa}{\mathfrak{a}}
\newcommand{\fn}{\mathfrak{n}}
\newcommand{\fX}{\mathfrak{X}}
\newcommand{\fD}{\mathfrak{D}}
\newcommand{\kk}{\mathbf{k}}
\newcommand{\one}{\mathbf{1}}
\newcommand{\CE}{\mathrm{CE}}
\newcommand{\Lot}{\otimes^{\mathbf{L}}}
\DeclareMathOperator{\Tor}{Tor}
\DeclareMathOperator{\Ext}{Ext}
\DeclareMathOperator{\Hom}{Hom}
\DeclareMathOperator{\im}{im}
\DeclareMathOperator{\ad}{ad}
\DeclareMathOperator{\Ann}{Ann}
\DeclareMathOperator{\gr}{gr}
\DeclareMathOperator{\Tot}{Tot}
\DeclareMathOperator{\Map}{Map}
\DeclareMathOperator{\cofib}{cofib}
\DeclareMathOperator{\fib}{fib}
\DeclareMathOperator{\Der}{Der}
\DeclareMathOperator{\id}{id}
\DeclareMathOperator{\spn}{span}
\newcommand{\RHom}{\mathbf{R}\!\operatorname{Hom}}
\newcommand{\Lie}{\mathrm{Lie}}

\begin{document}

\title[Finite-rank realizations of singular foliations]{A smooth singular foliation with no local\texorpdfstring{\\}{ } finite-rank Lie algebroid realization}

\author{Zeyu Zeng}
\address{Department of Mathematics, University of Illinois Urbana-Champaign}

\date{\today}

\begin{abstract}
A realization of a singular foliation $\cF$ is a Lie algebroid whose anchor maps its sections onto $\cF$. Androulidakis and Zambon asked whether every singular foliation admits a realization near each point. We show that the answer is negative for smooth foliations: we construct eight smooth vector fields on $S^{11}$ that generate a singular foliation with no finite-rank realization on any neighborhood of a certain point. The construction rests on a family of polynomial foliations $\cF_N$ on $\R^{11}$, $N\geq 2$ even, each minimally generated by eight vector fields at the origin, whose least realizing rank at the origin is exactly $8+N$. The lower bound comes from a degree-three cohomology class of the isotropy Lie algebra, which must vanish after pullback to the isotropy of any realization; a weight argument in a Koszul complex shows that killing it requires a kernel of dimension at least $N$. The upper bound is attained by an explicit polynomial Lie algebroid. Copies of the $\cF_N$ placed in disjoint balls accumulating at a point give the smooth example. The question remains open for real analytic foliations.
\end{abstract}

\maketitle

\section{Introduction}

Following \cite{AS,LGLS}, a \emph{singular foliation} on a manifold $X$ is a locally finitely generated $C^\infty_X$-submodule $\cF\subseteq\fX_X$ of the sheaf of vector fields that is closed under the Lie bracket. The basic examples come from Lie algebroids: if $A\to X$ is a Lie algebroid with anchor $\rho$, the image of $\rho$ on local sections is a singular foliation. We say that a finite-rank Lie algebroid $A\to U$ over an open set $U\subseteq X$ is a \emph{realization} of $\cF$ on $U$ if
\[
\im\bigl(\Gamma_{\mathrm{loc}}(A)\xrightarrow{\ \rho\ }\fX_U\bigr)=\cF|_U
\]
as sheaves. By a partition of unity one may equivalently use compactly supported sections. The finite-rank condition is essential: a finitely generated singular foliation is always the image of an infinite-rank Lie algebroid built from the free Lie algebra on its generators \cite[Exercise~3.1.7]{LGLRinv}. The condition on sheaves is stronger than asking that $\rho(A)$ and $\cF$ span the same subspace of $T_xX$ at every point $x$; see Remark~\ref{rem:spans}.

Not every singular foliation has a realization on the whole manifold. The rank of a realization bounds the number of generators needed at every point, and Androulidakis and Zambon \cite[Lemma~1.3]{AZ} constructed a singular foliation of $\R^2$ for which this number is unbounded. Right after that lemma they observe that it is not clear whether such examples exist on compact manifolds, or even locally. Laurent-Gengoux, Louis and Ryvkin list the local question and its finitely generated version among the open problems on singular foliations \cite[Questions~1.3 and~1.4]{LGLR} (Questions~3.1.3 and~3.1.4 in the arXiv version \cite{LGLRinv}): does every point have a neighborhood on which $\cF$ has a realization, and is every finitely generated singular foliation the image of a finite-rank Lie algebroid? We answer both questions negatively in the smooth category.

\begin{mainthm}\label{thm:A}
There exist eight smooth vector fields on $S^{11}$ and a point $o\in S^{11}$ such that the singular foliation $\cF$ generated by the eight fields has no realization on any neighborhood of $o$. Moreover, the germs of the eight fields at $o$ form a minimal set of generators of the stalk $\cF_o$.
\end{mainthm}

Theorem~\ref{thm:A} is deduced from a quantitative statement about two invariants. Let $x\in X$, let $R=C^\infty_{X,x}$ be the ring of germs at $x$ with maximal ideal $\fm$, and let $F=\cF_x$ be the stalk. By Nakayama's lemma, $\mu_x(\cF)=\dim_\R F/\fm F$ is the minimal number of generators of $F$. Let $r_x(\cF)$ be the least rank of a realization of $\cF$ on a neighborhood of $x$, with $r_x(\cF)=\infty$ if there is none. Reducing the anchor modulo $\fm$ shows that $r_x\geq\mu_x$.

\begin{mainthm}\label{thm:B}
For every even integer $N\geq 2$ there is a singular foliation $\cF_N$ on $\R^{11}$, generated by eight polynomial vector fields, such that
\[
\mu_0(\cF_N)=8,\qquad r_0(\cF_N)=8+N.
\]
More precisely, no smooth Lie algebroid of rank less than $8+N$ realizes $\cF_N$ on a neighborhood of $0$, while $\cF_N$ is realized on all of $\R^{11}$ by a Lie algebroid structure on the trivial bundle of rank $8+N$ with polynomial anchor and structure functions.
\end{mainthm}

The invariant $\mu_x$ is locally bounded: if $\cF$ is generated by $k$ vector fields on a neighborhood of $x$, then $\mu_y(\cF)\leq k$ for every $y$ in that neighborhood. For this reason the example of \cite{AZ}, in which the isotropy dimensions grow, has to escape to infinity and cannot accumulate at a point. The difference $r_x-\mu_x$ is not subject to this constraint, and Theorem~\ref{thm:B} shows that it can be arbitrarily large while $\mu_x$ stays equal to eight. To prove Theorem~\ref{thm:A} we place rescaled copies of $\cF_2,\cF_4,\cF_6,\dots$ in disjoint balls that converge to a point $o$ (Section~\ref{sec:A}). The resulting foliation is still generated by eight global vector fields, but a realization near $o$ would need rank at least $8+N$ for every $N$.

The gap between $\mu_x$ and $r_x$ was first observed by Laurent-Gengoux, Lavau and Strobl. Using the universal Lie $\infty$-algebroid of a singular foliation, they showed that a realization of minimal rank cannot exist if the ternary bracket of the isotropy Lie $\infty$-algebra at a point leaf is not exact, and they gave an example of this kind built from the Fermat cubic \cite[Proposition~4.27, proof of Proposition~4.29, and Example~4.32]{LGLS}; see \cite[\S2.1.3]{LGL} for a formulation in terms of Lie--Rinehart algebras and $\Tor$. In the opposite direction, Davis, Hung, Ko and Qi realized the foliations of vector fields vanishing to a prescribed order at a point by Lie algebroids of minimal rank \cite[Corollary~2.7]{DHKQ}. What is new in Theorem~\ref{thm:B} is that the gap $r_x-\mu_x$ is computed exactly and can be made arbitrarily large.

\subsection*{Outline of the proof}
The lower bound in Theorem~\ref{thm:B} comes from an obstruction class at a point leaf. Let $x$ be a point leaf, so that $\fg=F/\fm F$ is a Lie algebra, the isotropy Lie algebra of $\cF$ at $x$, and let $M=\Tor^R_1(F,\R)$. In Section~\ref{sec:isotropy} we take the Jacobiator of a bracket lifted to a minimal free cover of $F$ and reduce it modulo $\fm$; this gives a class
\[
\kappa_x\in H^3_{\CE}\bigl(\fg;\Tor^R_1(F,\R)\bigr),
\]
which is the ternary class of \cite{LGLS} written in terms of first syzygies. A realization $A$ near $x$ induces a surjection of Lie algebras $\pi\colon A_x\twoheadrightarrow\fg$ with $\pi^*\kappa_x=0$ (Proposition~\ref{prop:pullback}). Hence
\[
r_x(\cF)\ \geq\ \mu_x(\cF)+\nu_\fg(\kappa_x),
\]
where $\nu_\fg(\kappa_x)$ is the least dimension of the kernel of a surjection of finite-dimensional Lie algebras onto $\fg$ along which $\kappa_x$ pulls back to zero. For the foliations $\cF_N$ the isotropy Lie algebra at the origin is abelian of dimension eight, and $\kappa_0$ maps to the class $\alpha_1\wedge\alpha_2\wedge\beta\otimes1$ with coefficients in the complete intersection $W_N=\R[t_1,t_2]/(t_1^N,t_2^N)$ (Section~\ref{sec:fields}). Theorem~\ref{thm:rankbound} shows that killing this class requires a kernel of dimension at least $N$: any extension that kills it contains a nilpotent subalgebra of nilpotency class at least $N+1$ that maps onto the isotropy Lie algebra, and this is forced by comparing weights in a Koszul complex.

For the upper bound we enlarge a minimal free cover $H\to F$ by a free summand $P$ with zero anchor. This replaces the kernel $K$ by $K\oplus P$, and brackets between $H$ and $P$ can cancel the Jacobiator of a bracket on $H$. Section~\ref{sec:relative} sets up this extension problem: once a bracket on the kernel and compatible actions are fixed, the obstruction is a single cohomology class (Theorem~\ref{thm:relative}), and a central enlargement of the kernel changes it through a connecting homomorphism (Proposition~\ref{prop:central}). In Section~\ref{sec:upper} we carry this out explicitly for $\cF_N$. The resulting Lie algebroid has polynomial structure functions, and its isotropy Lie algebra at the origin is the extension that attains the lower bound of Theorem~\ref{thm:rankbound}.

The stalk of the foliation of Theorem~\ref{thm:A} at $o$ is not finitely presented, and the obstruction is invisible at $o$ to every finite order: the derived reductions of $\cF_o$ modulo powers of $\fm_o$ agree with those of a realizable foliation (Section~\ref{sec:stalk}). Our method therefore says nothing about real analytic foliations, about foliations that admit a finite geometric resolution, or about the Fermat cubic example of \cite{LGLS}. For these the local question remains open.

\subsection*{Organization}
Section~\ref{sec:relative} treats the extension problem for a fixed free cover. Section~\ref{sec:isotropy} defines the isotropy class and proves the inequality above. Section~\ref{sec:rankbound} proves the lower bound for complete-intersection coefficients. Section~\ref{sec:fields} constructs the foliations $\cF_N$ and computes their isotropy class, and Section~\ref{sec:upper} constructs their realizations of rank $8+N$, completing the proof of Theorem~\ref{thm:B}. Section~\ref{sec:A} proves Theorem~\ref{thm:A}, and Section~\ref{sec:stalk} describes the stalk at the accumulation point.

\section*{Acknowledgments and use of AI tools}

The author thanks Nikolay Sheshko for numerous discussions and for introducing him to the world of Lie algebroids.

\subsection*{AI disclosure}
The author used ChatGPT 6.2 Astra (OpenAI) in developing the proofs of Theorems~\ref{thm:relative} and~\ref{thm:rankbound} and in editing the English of an earlier draft, and Claude Opus 5.5 (Anthropic) has been used as assistant to edit the English of the present version. The author has checked all AI-generated material and takes full responsibility for the content of the paper. AI tools (ChatGPT 6.3 Astra, OpenAI) also used in formal verifications.

\subsection*{Formal verification}

The principal results of this paper, including Theorems~\ref{thm:A} and~\ref{thm:B} in their local frame formulations, as well as Proposition~\ref{prop:surjection} and the ordinary and derived reduction statements of Proposition~\ref{prop:stalk}, have been formally verified in Lean~4 using Mathlib. The formalization also provides an alternative proof of Proposition~\ref{prop:surjection} based on finite jets.

All formalized proofs have been independently replayed through the Lean kernel and depend only on the standard axioms of Lean. The complete source code, together with a detailed account of the scope of the formalization and instructions for reproducing the verification, is available at \href{https://github.com/DerekZeyuZeng/SingFoli_Realization/releases/tag/v1.0.0}{\texttt{SingFoli\_Realization}, version~1.0.0}.

\section{Relative strictification of a free presentation}\label{sec:relative}

Throughout this section $x$ is a fixed point, $R=C^\infty_{X,x}$, and $F\subseteq\Der_\R R$ is the stalk of $\cF$ at $x$, viewed as a module of derivations of $R$. With the commutator bracket and the Leibniz rule, $F$ is a Lie--Rinehart algebra over $R$. An \emph{$F$-module} is an $R$-module $V$ with a flat $F$-connection, and we write $C^q_{\CE}(F;V)=\Hom_R(\Lambda^q_RF,V)$ for the Chevalley--Eilenberg complex with its usual differential. We do not assume that $F$ is projective over $R$.

By a \emph{strictification} of a free cover $A\to F$ we mean a Lie--Rinehart bracket on $A$ for which $A\to F$ is a morphism of Lie--Rinehart algebras. This section studies when a free cover can be strictified, possibly after adding a free summand with zero anchor. We first show that the kernel of the cover carries a canonical action up to maps that factor through finite free modules (\S\ref{ss:stable}). After fixing a bracket on the kernel and compatible actions (\S\ref{ss:kernel}), the remaining obstruction is a single cohomology class (\S\ref{ss:relative}), which can be killed by a central enlargement of the kernel (\S\ref{ss:central}). Theorem~\ref{thm:relative} and Proposition~\ref{prop:central} explain where the construction of Section~\ref{sec:upper} comes from, but the proofs of Theorems~\ref{thm:A} and~\ref{thm:B} do not depend on them: in Section~\ref{sec:upper} the Jacobi identity is checked directly.

\subsection{The stable action on syzygies}\label{ss:stable}
Fix a minimal free cover $\rho\colon H\twoheadrightarrow F$, that is, a surjection from a free module of rank $\mu_x$, and put $\Omega=\ker\rho$. Every surjection from a finite free module onto $F$ is isomorphic over $F$ to one of the form
\begin{equation}\label{eq:enlarge}
A=H\oplus R^r\xrightarrow{\ (\rho,0)\ }F,\qquad K=\Omega\oplus R^r.
\end{equation}
To see this, choose a basis of the given free module whose first $\mu_x$ elements map to a basis of $F/\fm F$. By Nakayama's lemma their images generate $F$, so after subtracting suitable combinations of the first $\mu_x$ basis elements from the others we may assume that the others map to zero. Any two minimal covers are isomorphic, since a lift of $\id_F$ between them is an isomorphism modulo $\fm$ and hence an isomorphism.

A Lie--Rinehart structure on a finite free cover of the stalk extends to a Lie algebroid realization on a neighborhood of $x$, because only finitely many identities among frame elements, and finitely many comparisons with the generators of $\cF$, have to hold on a common neighborhood. Thus $r_x(\cF)$ is the least rank of a finite free cover of $F$ that admits a strictification.

Let $\fD_F(K)$ be the Lie--Rinehart algebra of pairs $(X,D)$, where $X\in F$ and $D\colon K\to K$ is an $\R$-linear map with $D(fk)=fDk+X(f)k$; we call $X$ the \emph{symbol} of $D$. Let $\cP(K)\subseteq\fD_F(K)$ consist of the pairs $(0,D)$ for which the $R$-linear map $D$ factors through a finite free module. This is an ideal: if $(X,D)\in\fD_F(K)$ and $K\xrightarrow{u}R^m\xrightarrow{v}K$ are $R$-linear, then
\[
[D,vu]=(Dv-vX)u+v(Xu-uD),
\]
where $X$ acts on $R^m$ componentwise, and both maps in parentheses are $R$-linear.

\begin{proposition}\label{prop:stable}
The cover determines a canonical flat action $F\to\fD_F(K)/\cP(K)$, that is, an $R$-linear Lie algebra morphism that splits the symbol map. It is compatible with the identifications between the enlargements \eqref{eq:enlarge} for different $r$.
\end{proposition}

\begin{proof}
Choose a skew-symmetric bracket $b$ on $A$ that lifts the bracket of $F$ and satisfies the Leibniz rule with respect to $\rho$. For $X=\rho(a)$ put $D_X=b(a,-)|_K$. Replacing $a$ by $a+k$ with $k\in K$ changes $D_X$ by the restriction of the $R$-linear map $b(k,-)\colon A\to K$. Replacing $b$ by another such bracket changes $D_X$ by the restriction of a tensor with values in $K$. The curvature of $X\mapsto D_X$ is the restriction of $J_b(a,a',-)\colon A\to K$, where $J_b$ is the right-nested Jacobiator defined in Section~\ref{ss:formula}. All three maps factor through the finite free module $A$, so $X\mapsto D_X$ is well defined and flat modulo $\cP(K)$. It is $R$-linear in $X$ because the elements of $K$ have zero anchor.

For an enlargement by $R^r$, send $(X,D)$ to $(X,D\oplus X^{\oplus r})$; in the opposite direction, take the diagonal block on $K$. The off-diagonal blocks, and the difference between the new diagonal block and $X^{\oplus r}$, are $R$-linear and factor through a finite free module, so these two maps are mutually inverse on the quotients. Finally, if $T\colon A\to A'$ is a morphism over $F$ between two finite free covers, then $b'(Tu,Tv)-Tb(u,v)$ is a tensor with values in $K'$. Fixing $u$ and restricting $v$ to $K$ shows that $T$ is equivariant modulo maps that factor through $A$, and two such morphisms induce the same map on the quotients for the same reason.
\end{proof}

\subsection{Fixing the data on the kernel}\label{ss:kernel}
A strictification restricts to an $R$-bilinear Lie bracket on $K$, and through the adjoint action it lifts the stable action of Proposition~\ref{prop:stable}. We now fix these data in advance. Fix an $R$-bilinear Lie bracket on $K$ and let $Z=Z(K)$ be its center. Let $\fD^{\mathrm{Lie}}_F(K)\subseteq\fD_F(K)$ consist of the pairs $(X,D)$ for which $D$ is a derivation of this bracket. A \emph{coupling} is a Lie--Rinehart section $\chi\colon F\to\fD^{\mathrm{Lie}}_F(K)/\ad K$ of the symbol map. Pulling back the extension $0\to K/Z\xrightarrow{\ad}\fD^{\mathrm{Lie}}_F(K)\to\fD^{\mathrm{Lie}}_F(K)/\ad K\to0$ along $\chi$ gives the bottom row of
\begin{equation}\label{eq:coupling}
\begin{tikzcd}
0 \arrow[r] & K/Z \arrow[r] \arrow[d, equal] & A/Z \arrow[r] \arrow[d, dashed, "a"] & F \arrow[r] \arrow[d, equal] & 0\\
0 \arrow[r] & K/Z \arrow[r, "\ad"'] & D_\chi \arrow[r] & F \arrow[r] & 0,
\end{tikzcd}
\end{equation}
where $D_\chi$ consists of the derivations with symbol $X$ that represent $\chi(X)$, for $X\in F$.

The first obstruction $o_1\in\Ext^1_R(F,K/Z)$ is the difference of the classes of the two rows of \eqref{eq:coupling}, viewed as extensions of $R$-modules. If $o_1=0$, fix an isomorphism $a$ of module extensions as in \eqref{eq:coupling}; we call it the \emph{comparison}. It provides operators $\nabla_u$ on $K$ for $u\in A$, with $\nabla_k=\ad_k$ for $k\in K$, and a Lie--Rinehart bracket on $A/Z$. The operators $\nabla_u$ preserve $Z$, and on $Z$ they depend only on $\rho(u)$ and define a flat action of $F$. We look for a Lie--Rinehart bracket on $A$ that induces the given bracket on $A/Z$ and satisfies $[u,k]=\nabla_uk$ for $u\in A$ and $k\in K$. Every realization provides such data, through its adjoint action.

\subsection{A single relative class}\label{ss:relative}
This is a relative version of the classification of nonabelian extensions (compare \cite[Theorem~5.4]{ABR}): here the underlying module extension and the comparison $a$ are fixed, and $F$ may be singular. To handle it we use the simplicial free Lie--Rinehart resolution $L_\bullet\to F$ of \cite[\S4]{CLP}. The free Lie--Rinehart algebra on an anchored real vector space $V$ is $R\otimes_\R\Lie_{\mathrm{free}}(V)$ with the induced anchor, and $L_\bullet$ is obtained by iterating the resulting free--forgetful comonad. Each $L_p$ is a free $R$-module, and the augmentation $L_\bullet\to F$ is a resolution, as one sees from the extra degeneracy that exists after forgetting to real vector spaces.

Let $N^p$ denote cosimplicial normalization. For $j=1,2$ put
\[
\cC_{\geq j}(F;Z)=\Tot_{p\geq0,\,q\geq j}N^p\Hom_R(\Lambda^q_RL_\bullet,Z),\qquad D=\delta+(-1)^pd_{\CE},
\]
where $\delta$ is the alternating sum of the coface maps. Removing the column $q=1$ of linear cochains gives a fiber sequence
\begin{equation}\label{eq:fiberseq}
\cC_{\geq2}(F;Z)\longrightarrow\cC_{\geq1}(F;Z)\longrightarrow\RHom_R(F,Z)[-1],
\end{equation}
because the normalized complex of $L_\bullet$ is a projective resolution of $F$. The cutoff $q\geq2$ reflects the fact that the module extension has been fixed.

\begin{theorem}[Relative criterion]\label{thm:relative}
For the fixed data \eqref{eq:coupling} there is a canonical obstruction class
\[
\kappa_{\mathrm{rel}}(A,K,\chi,a)\in H^3\bigl(\cC_{\geq2}(F;Z)\bigr),
\]
which vanishes if and only if $A$ carries a Lie--Rinehart bracket with these data. Equivalently, one can test, in order, a mixed bracket obstruction $o_2\in\Ext^1_R(\Lambda^2_RF,Z)$ and, when $o_2=0$, a Jacobi obstruction $o_3\in H^3_{\CE}(F;Z)$. Consequently $r_x(\cF)$ is $\mu_x$ plus the least $r$ in \eqref{eq:enlarge} for which some kernel bracket, coupling and comparison pass the three tests $o_1=o_2=o_3=0$.
\end{theorem}

\begin{proof}
Pull the module extension back to $L_0$, obtaining $A_0=L_0\times_FA$; it splits over $R$ because $L_0$ is free. Choose a skew-symmetric Leibniz bracket $b_0$ on $A_0$ that induces the prescribed bracket on the quotient and the prescribed mixed brackets. Such a bracket exists: using a splitting $A_0=L_0\oplus K$, the actions of lifted elements are operators $D_X$ on $K$, and the quotient bracket prescribes the difference between the bracket of two lifts and the lift of their bracket as an alternating tensor with values in $K/Z$. Since $L_0$ is free, this tensor lifts to $\Theta\colon\Lambda^2_RL_0\to K$, and we put
\[
[(X,k),(Y,l)]_0=\bigl([X,Y],\,D_Xl-D_Yk+[k,l]_K+\Theta(X,Y)\bigr).
\]
Its mixed Jacobiators vanish, because each $D_X$ acts by derivations and $[D_X,D_Y]-D_{[X,Y]}=\ad_{\Theta(X,Y)}$. Since the quotient bracket satisfies the Jacobi identity, the remaining Jacobiator $J$ descends to a $Z$-valued $3$-form on $L_0$, and the insertion identity for a skew bracket, written out in the proof of Proposition~\ref{prop:class} below, gives $d_{\CE}J=0$.

The two face maps $L_1\rightrightarrows L_0$ pull $b_0$ back to two brackets on the same module $L_1\times_FA$; here pullback over $F$ uses the bracket of $L_1$ in the first factor and the bracket of $A$ in the second. Since their mixed brackets agree, their difference $\eta=d_0^*b_0-d_1^*b_0$ is a normalized $Z$-valued $2$-form on $L_1$, and the simplicial identities give $\delta\eta=0$. Changing a bracket by a central $2$-form on the quotient changes its Jacobiator by the differential of that form. It follows that $\delta J=d_{\CE}\eta$, so $J+\eta$ is a cocycle of the total complex. Replacing $b_0$ by $b_0+\theta$ changes it by $D\theta$. This defines $\kappa_{\mathrm{rel}}$.

All cochains of degree two in the relative complex have bidegree $(0,2)$. Therefore $\kappa_{\mathrm{rel}}=0$ means that $b_0$ can be chosen with $J=0$ and $\eta=0$ simultaneously. The condition $\eta=0$ is exactly descent to $A$. Indeed, $L_1\to L_0\times_FL_0$ is surjective, since every difference of two lifts lies in the image of $d_0-d_1$ and the degeneracy supplies the diagonal; so $\eta=0$ means that the second component of the bracket of two lifts does not depend on the lifts. It then defines the required bracket on $A$, and $J=0$ gives the Jacobi identity. Conversely, a strict bracket on $A$ pulls back to a bracket with $J=0$ and $\eta=0$.

We now describe the two successive tests without the simplicial resolution. Choose a Leibniz bracket $b$ on $A$ that lifts the bracket on $A/Z$, for instance by lifting the brackets of frame elements. Its mixed defect
\[
t(u,k)=\nabla_uk-b(u,k)
\]
is $R$-bilinear, takes values in $Z$, and is alternating on $K\times K$. We check that it induces a map on $I=\ker(\Lambda^2A\to\Lambda^2F)$, which is the image of $A\otimes K\to\Lambda^2A$. After localizing at a minimal prime of $R$, which is a field because $R$ is reduced, the inclusion $K\subset A$ splits, and alternation on $K$ suffices. The resulting vanishing on the kernel of $A\otimes K\to I$ then holds over $R$, because $Z\subset A$ and a free module over a reduced ring injects into the product of its localizations at the minimal primes.

The image of $t\colon I\to Z$ under the connecting map of $0\to I\to\Lambda^2A\to\Lambda^2F\to0$ is $o_2$. Changing $b$ changes $t$ by a restriction, so $o_2$ vanishes exactly when a $Z$-valued tensor can be added to $b$ to obtain the prescribed mixed brackets. For such a bracket the Jacobiator descends to a closed $Z$-valued $3$-form on $F$, by the same mixed Jacobi computation as above. Two such brackets differ by a $Z$-valued $2$-form on $F$, so the class $o_3$ is well defined, and it vanishes if and only if a strict bracket exists. Pulling back this bracket represents $\kappa_{\mathrm{rel}}$ by $(J,0)$, the image of $o_3$.

More precisely, the map $[J+\eta]\mapsto[\eta]$ to $H^1\bigl(N^\bullet\Hom_R(\Lambda^2L_\bullet,Z)\bigr)$ sends $\kappa_{\mathrm{rel}}$ to zero exactly when $o_2=0$, by the descent argument, and its kernel is canonically $H^3_{\CE}(F;Z)$. Indeed, once $\eta=0$, the equation $\delta J=0$ makes $J$ descend to $F$, and any coboundary relating two such representatives comes from some $\theta$ with $\delta\theta=0$, which likewise descends to $F$.
\end{proof}

\begin{remark}[Independence of the resolution]\label{rem:resolutions}
The class $\kappa_{\mathrm{rel}}$ is natural with respect to maps of augmented simplicial Lie--Rinehart resolutions of $F$ that are degreewise projective over $R$: pulling back $b_0$ pulls back both components of the cocycle. By the comparison theorem for projective resolutions and the Dold--Kan correspondence, such a map is a simplicial homotopy equivalence of the underlying simplicial $R$-modules. Applying exterior powers levelwise preserves simplicial homotopies, because the identities satisfied by their components involve only composition. Each complex of fixed arity is therefore mapped quasi-isomorphically, and the filtration by arity, which lies in the first quadrant, shows that the map of total complexes is a quasi-isomorphism.
\end{remark}

\subsection{Central enlargement and the connecting map}\label{ss:central}
Let $0\to Z\xrightarrow{i}V\to P\to0$ be an exact sequence of $F$-modules with $P$ finite free over $R$. Form the pushouts
\begin{equation}\label{eq:pushout}
\begin{tikzcd}
Z \arrow[r, hook] \arrow[d, hook, "i"'] & K \arrow[r, hook] \arrow[d, hook] & A \arrow[r, two heads] \arrow[d, hook] & F \arrow[d, equal]\\
V \arrow[r, hook] & K'=K\oplus_ZV \arrow[r, hook] & A'=A\oplus_ZV \arrow[r, two heads] & F.
\end{tikzcd}
\end{equation}
Give $K'$ the bracket of $K$, with $V$ central in $K'$; then $Z(K')=V$. The operators $\nabla$ on $K$ and the action of $F$ on $V$ agree on $Z$, so together they define operators on $K'$. Since $A'/V=A/Z$ and $K'/V=K/Z$, they also induce a coupling and a comparison for $A'$. As an $R$-module, $A'$ is isomorphic to $A\oplus P$.

\begin{proposition}\label{prop:central}
For these induced data $\kappa'_{\mathrm{rel}}=i_*\kappa_{\mathrm{rel}}$, and $o_2'=0$ if and only if $o_2=0$. When $o_2=0$, the enlarged cover admits a strict bracket with the induced data if and only if
\begin{equation}\label{eq:connecting}
-o_3\ \in\ \im\bigl(H^2_{\CE}(F;P)\xrightarrow{\ \partial\ }H^3_{\CE}(F;Z)\bigr).
\end{equation}
\end{proposition}

\begin{proof}
Over $L_0$, extend $b_0$ by the action on $V$ and by the zero bracket between two elements of $V$. The graph of $-i$ on $Z$ is an ideal, because the two actions agree on $Z$. Both the Jacobiator and the difference on $L_1$ are pushed forward by $i$, which proves the first claim. To compute the mixed defect, choose an $R$-splitting $V=Z\oplus P$. Keep the old preliminary bracket on $A$, prescribe the action on lifts of elements of $P$, and take the zero bracket on the new summand. The mixed defect is then $it$ on $A\otimes K$ and zero on the other summands. Thus $o_2'=i_*o_2$, which vanishes only if $o_2$ does, because $i$ splits over $R$. Once the mixed brackets hold, the same construction sends $o_3$ to $i_*o_3$. The coefficient sequence is split over $R$, so it gives a short exact sequence of Chevalley--Eilenberg cochain complexes even though $F$ is not projective, and the long exact sequence proves \eqref{eq:connecting}.
\end{proof}

In particular, an extension that splits as a sequence of $F$-modules cannot kill a nonzero class $o_3$, since then $\partial=0$. A sequence that splits only over $R$, on the other hand, can have $\partial\neq0$.

\begin{remark}[Universal property of a coefficient change]\label{rem:universal}
Let $\cU=U_R(F)$ be the universal enveloping algebra of $F$. The functor $\cC_{\geq2}(F;-)$ is represented in $\cD(\cU)$ by a complex $T_F$, constructed as follows. Take the simplicial Chevalley--Eilenberg chains $\cU\otimes_R\Lambda^qL_p$, placed in degree $-p-q$, divide out the arities $q<2$, and normalize in the simplicial direction; the differential uses the maps $L_p\to F\to\cU$, with signs dual to those of $D$. The terms of $T_F$ are projective, because normalization splits off a direct summand and each $L_p$ is free. Since $T_F$ is bounded above, the ordinary Hom complex out of $T_F$ computes $\RHom_\cU(T_F,-)$. A representative $\kappa\colon T_F[-3]\to Z$ of the relative class therefore gives
\[
\Map(\cofib\kappa,V)\simeq\fib_0\bigl(\Map(Z,V)\xrightarrow{\ \kappa^*\ }\Map(T_F[-3],V)\bigr),
\]
so maps out of $\cofib\kappa$ are coefficient maps $Z\to V$ together with a nullhomotopy of the image of $\kappa$. The conditions in \eqref{eq:pushout} that $Z\to V$ be injective with finite free cokernel are not part of this description.
\end{remark}

\section{The isotropy class and its pullbacks}\label{sec:isotropy}

\subsection{A formula on the first syzygies}\label{ss:formula}
We now derive a necessary condition for the existence of a realization that does not depend on the data fixed in Section~\ref{sec:relative}. Assume that $x$ is a point leaf, that is, every element of $F$ vanishes at $x$. Then $X(f)\in\fm$ for all $X\in F$ and $f\in R$, so $\fm F$ is a Lie ideal of $F$. Let $\kk=R/\fm=\R$ and choose a minimal free cover
\begin{equation}\label{eq:mincover}
0\longrightarrow K\longrightarrow H\xrightarrow{\ \rho\ }F\longrightarrow0,\qquad K\subseteq\fm H.
\end{equation}
Here $H$ has rank $\mu_x(\cF)$, and $K$ need not be finitely generated. Since $K\subseteq\fm H$, the long exact sequence for $\Tor^R_*(-,\kk)$ gives
\[
H/\fm H\cong\fg=F/\fm F,\qquad K/\fm K\cong M=\Tor^R_1(F,\kk).
\]
We call $\fg$ the \emph{isotropy Lie algebra} of $\cF$ at $x$.

Choose a skew-symmetric $\R$-bilinear bracket $b$ on $H$ that lifts the bracket of $F$ and satisfies $b(u,fv)=fb(u,v)+\rho(u)(f)v$; for instance, lift the brackets of basis elements and extend by the Leibniz rule. We use the right-nested Jacobiator
\[
J_b(u,v,w)=\sum_{\mathrm{cyc}}b(u,b(v,w)).
\]
It takes values in $K$, and it is $R$-multilinear and alternating: multiplying the last argument by $f$ produces the extra term $\bigl([\rho(u),\rho(v)]-\rho(b(u,v))\bigr)(f)\,w$, which vanishes because $\rho$ intertwines $b$ with the bracket of vector fields.

\begin{proposition}\label{prop:class}
The formulas
\[
\bar u\cdot\bar k=\overline{b(u,k)},\qquad j_b(\bar u,\bar v,\bar w)=\overline{J_b(u,v,w)}
\]
give a $\fg$-module structure on $M$ and a cocycle $j_b\in Z^3_{\CE}(\fg;M)$. The action and the class $\kappa_x=[j_b]$ do not depend on the choices in \eqref{eq:mincover} or on $b$.
\end{proposition}

\begin{proof}
Since $\rho(K)=0$ and the vector fields $\rho(H)$ preserve $\fm$, we have
\[
b(H,K)\subseteq K,\qquad b(\fm H,K)+b(H,\fm K)\subseteq\fm K,
\]
so the action is well defined. The failure of the action to be a representation is the reduction of $J_b(u,v,k)$, which lies in $\fm K$ because $k\in\fm H$ and $J_b$ is $R$-multilinear.

For any skew-symmetric bilinear operation one has the alternating insertion identity
\begin{align*}
0={}&\sum_{i=0}^3(-1)^ib\bigl(u_i,J_b(u_0,\dots,\widehat{u_i},\dots,u_3)\bigr)\\
&+\sum_{i<j}(-1)^{i+j}J_b\bigl(b(u_i,u_j),u_0,\dots,\widehat{u_i},\dots,\widehat{u_j},\dots,u_3\bigr).
\end{align*}
To prove it, expand $J_b$: the nested terms cancel in pairs, and so do the terms that bracket two brackets. Reducing modulo $\fm K$ gives $d_{\CE}j_b=0$.

Any other bracket has the form $b+\phi$ with $\phi\colon\Lambda^2_RH\to K$ $R$-linear. Since $\phi(H,K)\subseteq\fm K$, the action is unchanged, and expanding gives $j_{b+\phi}-j_b=d_{\CE}\bar\phi$. Finally, a lift of $\id_F$ between two minimal free covers is an isomorphism modulo $\fm$, hence an isomorphism over $R$. By naturality of $\Tor$ it induces the canonical identification of the syzygy fibers, and transporting the bracket along it proves the claim.
\end{proof}

The class $\kappa_x$ is the ternary class of \cite[Definition~4.28]{LGLS} and \cite[\S2.1.3]{LGL}, written in terms of first syzygies, up to the sign convention for the Jacobiator. To compare, take a free resolution $\cdots\to E_{-3}\to E_{-2}\xrightarrow{\partial}H\to F$. After tensoring with $\kk$, the map $\partial$ identifies the first homology of the resolution with $K/\fm K$. The identity relating the binary bracket to $\partial$ shows that this identification is equivariant, and the identity in arity three shows that the ternary bracket of three elements of $H$ maps to $\pm J_b$. The proof above uses only the cover \eqref{eq:mincover}, not a full resolution.

\subsection{Arbitrary changes of presentation}\label{ss:pullback}

\begin{proposition}\label{prop:pullback}
Every realization $A$ near $x$ induces a surjection of Lie algebras $\pi\colon A_x\twoheadrightarrow\fg$, where $A_x$ is the fiber of the vector bundle $A$ at $x$, and
\[
\pi^*\kappa_x=0\quad\text{in }H^3_{\CE}(A_x;\pi^*M).
\]
\end{proposition}

\begin{proof}
Let $L$ be the free module of germs of sections of $A$ at $x$. Since $x$ is a point leaf, $\fh=L/\fm L=A_x$ is a Lie algebra, and reducing the anchor $L\to F$ modulo $\fm$ gives $\pi$. Choose an $R$-linear lift $T$ in the diagram
\[
\begin{tikzcd}
L \arrow[r, two heads, "\rho_A"] \arrow[d, dashed, "T"'] & F \arrow[d, equal]\\
H \arrow[r, two heads, "\rho"'] & F.
\end{tikzcd}
\]
By the Leibniz rules, the bracket defect $D(a,b')=b(Ta,Tb')-T[a,b']_A$ takes values in $K$ and is $R$-bilinear. The Jacobi identity in $L$ gives the exact identity
\[
J_b(Ta,Tb',Tc)=\sum_{\mathrm{cyc}}\bigl(b(Ta,D(b',c))+D(a,[b',c]_A)\bigr).
\]
After reduction modulo $\fm$ this reads $\pi^*j_b=d_{\CE}\bar D$. Replacing $T$ by $T+S$ with $S\colon L\to K$ changes $\bar D$ by $d_{\CE}\bar S$, because $b(K,K)\subseteq\fm K$. Note that $T$ is only $R$-linear; it is not required to be compatible with the brackets.
\end{proof}

\begin{remark}[Comparison before strictification]\label{rem:comparison}
The same computation applies to any finitely generated Lie--Rinehart algebra over $R$ whose anchor vanishes at $x$. For a cover $p\colon H\to F$ one uses the composite anchor in the Leibniz rule; the Jacobiator lies in $\ker p$, as one sees by applying $p$, even when the anchor of $F$ is not injective. Let $f\colon F'\to F$ be a morphism of such algebras over $R$. Take minimal covers of both and lift $f$ to $T\colon H'\to H$, and define the defect as above, using the bracket $b'$ of $H'$ in place of a strict bracket. The expansion then has one additional term, $TJ_{b'}$. On the syzygy fibers $T$ induces $\Tor^R_1(f,\kk)$, which is equivariant because the defect vanishes modulo $\fm K$ when one argument is a syzygy of the source. Hence
\[
\bar f^*\kappa(F)=\Tor^R_1(f,\kk)_*\kappa(F').
\]
In particular this applies to $D_\chi\to F$ in \eqref{eq:coupling} once $a$ is fixed. For a strict free realization the source $\Tor_1$ vanishes. The comparison does not require identifying the centers of two different kernel brackets.
\end{remark}

\subsection{A universal factorization}\label{ss:universal}
For a finite-dimensional Lie algebra $\fg$, a $\fg$-module $M$ and a class $\omega\in H^3_{\CE}(\fg;M)$, define
\begin{equation}\label{eq:nu}
\nu_\fg(\omega)=\inf_{\substack{\pi\colon\fh\twoheadrightarrow\fg,\ \dim\fh<\infty\\ \pi^*\omega=0}}\dim\ker\pi,\qquad\inf\emptyset=\infty.
\end{equation}
If a morphism of coefficients $M\to W$ carries $\kappa_x$ to $\omega$, then
\begin{equation}\label{eq:mainineq}
r_x(\cF)\ \geq\ \mu_x(\cF)+\nu_\fg(\kappa_x)\ \geq\ \mu_x(\cF)+\nu_\fg(\omega).
\end{equation}
The first inequality follows from Proposition~\ref{prop:pullback} and the second from naturality. The invariant $\nu_\fg$ depends only on the isotropy data at $x$; to show that \eqref{eq:mainineq} is an equality one must, in addition, construct a Lie algebroid near $x$, which we do for our examples in Section~\ref{sec:upper}.

For a fixed $\pi$, the vanishing of $\pi^*\omega$ can be tested for all coefficients at once. In the derived $\infty$-category $\cD_\fg=\cD(U\fg)$ of left $U\fg$-modules, let $\one$ denote the trivial module and form the cofiber sequence
\begin{equation}\label{eq:cofiber}
B_\pi=U\fg\Lot_{U\fh}\one\xrightarrow{\ \epsilon_\pi\ }\one\xrightarrow{\ u_\pi\ }C_\pi.
\end{equation}
All shifts are cohomological. Using the Chevalley--Eilenberg resolution, choose a map $\one\to M[3]$ that represents $\omega$.

\begin{proposition}\label{prop:factorization}
For every $Y\in\cD_\fg$ there is a natural homotopy fiber sequence of mapping spaces, based at zero,
\[
\Map_{\cD_\fg}(C_\pi,Y)\xrightarrow{\ u_\pi^*\ }\Map_{\cD_\fg}(\one,Y)\xrightarrow{\ \pi^*\ }\Map_{\cD_\fh}(\one,\pi^*Y).
\]
Thus factorizations of $\omega$ through $u_\pi$, together with the homotopy that makes the triangle commute, form the space of nullhomotopies of $\pi^*\omega$.
\end{proposition}

\begin{proof}
Apply $\Map_{\cD_\fg}(-,Y)$ to \eqref{eq:cofiber}. Derived induction is left adjoint to restriction, and under this adjunction precomposition with the counit $\epsilon_\pi$ corresponds to restriction along $\pi$. This gives the fiber sequence, and taking homotopy fibers over $\omega$ gives the second assertion.
\end{proof}

Let $P=\ker\pi$. By the Poincar\'e--Birkhoff--Witt theorem, $U\fg\cong\one\otimes_{UP}U\fh$ as right $U\fh$-modules, and $U\fh$ is free as a left $UP$-module, so $H^{-i}B_\pi=H_i(P;\R)$ by associativity of derived tensor products. The counit is an isomorphism on $H^0$, so $H^{-i-1}C_\pi=H_i(P;\R)$ for $i\geq1$, with $\fg$ acting through the adjoint action on $P$. To identify the action, note that $z\mapsto1\otimes z$ is a quasi-isomorphism from the Chevalley--Eilenberg chain complex of $P$ to $U\fg\otimes\Lambda^\bullet\fh$, by comparison of free $UP$-resolutions, and that for a cycle $z$ and $x\in\fh$ the boundary of $1\otimes(x\wedge z)$ is $\pi(x)\otimes z-1\otimes\ad_xz$. Since $M[3]\in\cD_\fg^{\geq-3}$, every map from $C_\pi$ to $M[3]$ factors through $\tau_{\geq-3}C_\pi$, with a contractible space of choices, and $\tau_{\geq-3}C_\pi$ fits into the triangle
\[
H_2(P;\R)[3]\longrightarrow\tau_{\geq-3}C_\pi\longrightarrow H_1(P;\R)[2]\longrightarrow H_2(P;\R)[4].
\]
The homology of $P$ does not determine $C_\pi$ as an object under $\one$: Remark~\ref{rem:kernels} gives two extensions with isomorphic kernels for which the pullbacks of the same class differ.

\section{A rank bound from a Koszul complex}\label{sec:rankbound}

Let $\fa$ be a finite-dimensional real abelian Lie algebra and let $\alpha_1,\alpha_2,\beta\in\fa^*$ be linearly independent. Put $S=\R[t_1,t_2]$, let $f_1,f_2\in S$ be a homogeneous regular sequence of positive degrees $d_1,d_2$, put $s=\min(d_1,d_2)$, and let $\fa$ act on $W=S/(f_1,f_2)$ by
\[
X\cdot w=\bigl(\alpha_1(X)t_1+\alpha_2(X)t_2\bigr)w.
\]
This is a representation, because $\fa$ is abelian and multiplication operators commute. The Chevalley--Eilenberg differential of a cochain with values in $W$ is the wedge product with $t_1\alpha_1+t_2\alpha_2$, so the cochain
\[
\omega_W=\alpha_1\wedge\alpha_2\wedge\beta\otimes1
\]
is closed; we also write $\omega_W$ for its class.

\begin{theorem}\label{thm:rankbound}
Every surjection $\pi\colon\fh\twoheadrightarrow\fa$ from a finite-dimensional Lie algebra with $\pi^*\omega_W=0$ satisfies $\dim\ker\pi\geq s$. If equality holds, then $\fh$ is nilpotent of class $s+1$ and its lower central series satisfies
\[
\gamma_2\fh=\ker\pi,\qquad\dim(\gamma_j\fh/\gamma_{j+1}\fh)=1\quad(2\leq j\leq s+1).
\]
For $W_N=S/(t_1^N,t_2^N)$ one has $\nu_\fa(\omega_{W_N})=N$.
\end{theorem}

The idea of the proof is to split the Chevalley--Eilenberg differential into the part that comes from the bracket of $\fh$ and the part that comes from the action on $W$. The latter is a Koszul differential, whose cohomology is given by $\Tor^S_*(\R,W)$, and the lower central series of $\fh$ limits the weights in which a primitive of $\pi^*\omega_W$ can occur.

\begin{lemma}\label{lem:nilpotent}
Every surjection from a finite-dimensional Lie algebra onto $\fa$ restricts to a surjection from a nilpotent subalgebra $\fn$. If $\fn$ has nilpotency class $c$, then $c\leq1+\dim\ker(\pi|_\fn)$.
\end{lemma}

\begin{proof}
Let $\fn$ be a subalgebra of least dimension among those that still map onto $\fa$. For $x\in\fn$ let $D=\ad_x|_\fn$. For $m$ large, the Fitting decomposition gives $\fn=\ker D^m\oplus\im D^m$. The first summand is a subalgebra: by the Leibniz rule $D^{2m}[y,z]=\sum_k\binom{2m}{k}[D^ky,D^{2m-k}z]$, so the bracket of two elements of $\ker D^m$ lies in $\ker D^{2m}=\ker D^m$. The second summand lies in $[\fn,\fn]$ and therefore maps to zero, because $\fa$ is abelian. By minimality $\fn=\ker D^m$. Thus $\ad_x$ is nilpotent on $\fn$ for every $x\in\fn$, and $\fn$ is nilpotent by Engel's theorem. Finally, the nonzero terms of the lower central series of $\fn$ decrease strictly, and $\gamma_2\fn\subseteq\ker(\pi|_\fn)$, which proves the inequality.
\end{proof}

\subsection{The graded coefficient calculation}\label{ss:graded}
Grade $S$ by giving each $t_i$ weight $-1$. For a finite-dimensional graded vector space $Y$ we write $[Y]=\sum_w\dim(Y_w)\,v^w\in\mathbb Z[v,v^{-1}]$ for its character, where $v$ is a formal variable.

Replace $\fh$ by the subalgebra $\fn$ of Lemma~\ref{lem:nilpotent} and use the same letters for the pulled-back forms, which are still linearly independent. Give $\fn^*$ the increasing filtration
\[
L_j\fn^*=\Ann(\gamma_{j+1}\fn),\qquad\gamma_1\fn=\fn,\quad\gamma_{j+1}\fn=[\fn,\gamma_j\fn].
\]
The weights of $\gr_L\fn^*$ range from $1$ to $c$. In weight one put $U=\spn(\alpha_1,\alpha_2)$, and let $B=(\gr_L\fn^*)/U$. Filter $C^r=\Lambda^r\fn^*\otimes W$ by total weight, using the exterior powers of $L$ and giving a homogeneous polynomial of degree $d$ the weight $-d$; thus $L_jC^r$ consists of the elements of weight at most $j$. Write
\[
d_{\CE}=d_0+\delta,\qquad\delta=(t_1\alpha_1+t_2\alpha_2)\wedge(-),
\]
where $d_0$ is the differential with trivial coefficients. Both preserve $L$: for $d_0$ this follows on one-forms from $[\gamma_i\fn,\gamma_j\fn]\subseteq\gamma_{i+j}\fn$, and hence on exterior powers. In any basis adapted to $L$ that contains $\alpha_1,\alpha_2$, the operator $\delta$ is homogeneous of weight zero.

\begin{lemma}\label{lem:character}
The character of the associated graded of the second cohomology of $\delta$ is
\begin{equation}\label{eq:character}
[\gr_LH^2(C,\delta)]=v^2\Bigl(1+(v^{-d_1}+v^{-d_2})[B]+v^{-d_1-d_2}\lambda^2[B]\Bigr),\qquad\lambda^2[B]=[\Lambda^2B].
\end{equation}
In particular, if $c\leq s$, then $H^2(C/L_2C,\delta)=0$.
\end{lemma}

\begin{proof}
Choose a splitting of the filtration $L$ on $\fn^*$ and a homogeneous complement of $U$. The resulting weight decomposition is preserved by $\delta$, so the cohomology of $\delta$ computes the associated graded in the statement. On the factor $\Lambda^\bullet U\otimes W$ the operator $\delta$ is the cochain Koszul complex of $t_1,t_2$, and it acts trivially on the complementary factor $\Lambda^\bullet B$. Exterior duality identifies the cohomology of $(\Lambda^\bullet U\otimes W,\delta)$ in degree $2-j$ with
\[
\det U\otimes\Tor^S_j(\R,W).
\]
Indeed, $\Lambda^{2-j}U=\det U\otimes\Lambda^jU^*$, and under this identification wedging with $\sum_it_i\alpha_i$ becomes Koszul contraction, up to the usual sign; the dual basis of $U^*$ has weight $-1$, like $t_1$ and $t_2$. Computing $\Tor$ from the Koszul resolution of $W$, whose differential vanishes after tensoring with $\R$, gives the characters
\[
1,\qquad v^{-d_1}+v^{-d_2},\qquad v^{-d_1-d_2}
\]
for $j=0,1,2$. Tensoring with $\Lambda^jB$ to reach total degree two and summing over $j$ proves \eqref{eq:character}.

Since the coefficients in \eqref{eq:character} are dimensions, the weights that occur can be read off from it: the three summands have weights at most $2$, $2+c-s$ and $2+2c-d_1-d_2$, respectively. If $c\leq s$, all of these are at most two. In the chosen splitting, the quotient $C/L_2C$ consists exactly of the weights greater than two, so $H^2(C/L_2C,\delta)=0$.
\end{proof}

\begin{proof}[Proof of Theorem~\ref{thm:rankbound}]
Suppose that $\pi^*\omega_W=0$. Then the pullback of $\omega_W$ to the subalgebra $\fn$ of Lemma~\ref{lem:nilpotent} also vanishes. We claim that $c>s$. Suppose instead that $c\leq s$, and work in the quotient complex $Q=C/L_2C$. The image of $\omega_W$ in $Q$ is nonzero, since it has weight three and polynomial degree zero. Let $u\in Q^2$ satisfy $d_{\CE}u=\omega_W$, write $u=\sum_{d=0}^mu_d$ according to polynomial degree with $u_m\neq0$, and choose $u$ with $m$ as small as possible. Since $d_0$ preserves polynomial degree and $\delta$ raises it by one, the component of $d_{\CE}u$ of polynomial degree $m+1$ is $\delta u_m$, so $\delta u_m=0$. By Lemma~\ref{lem:character}, $u_m=\delta w_{m-1}$ for some $w_{m-1}$ of polynomial degree $m-1$. If $m=0$, this forces $u_0=0$, a contradiction. If $m>0$, then $u-d_{\CE}w_{m-1}$ is a primitive with smaller top degree, contradicting the minimality of $m$. Hence, by Lemma~\ref{lem:nilpotent},
\[
s+1\leq c\leq1+\dim\ker(\pi|_\fn)\leq1+\dim\ker\pi.
\]
If equality holds throughout, then $\dim\fn=\dim\fh$ because both map onto $\fa$, so $\fn=\fh$; moreover $\gamma_2\fh=\ker\pi$, and every step of the lower central series from $\gamma_2\fh$ on drops the dimension by exactly one.

For sharpness, let $W=W_N$, so that $s=N$. Extend $\alpha_1,\alpha_2,\beta$ to a basis of $\fa^*$, and let $e_1,e_2,e_3,\dots$ be the dual basis of $\fa$. Adjoin $u_1,\dots,u_N$ to $\fa$, with the only nonzero brackets, up to skew-symmetry,
\begin{equation}\label{eq:extremal}
[e_2,e_3]=u_1,\qquad[e_2,u_j]=u_{j+1}\quad(1\leq j<N).
\end{equation}
This is a Lie algebra: it is the semidirect product of the line spanned by $e_2$ with the abelian ideal spanned by the other basis vectors. Let $\pi$ be the projection onto $\fa$, and put $\theta_j=u_j^*$ and $\theta_0=\beta$. Then $d_0\theta_j=-\alpha_2\wedge\theta_{j-1}$ for $j\geq1$, and a telescoping computation gives
\[
d_{\CE}\Bigl(\sum_{j=1}^Nt_2^{j-1}\alpha_1\wedge\theta_j\Bigr)=\alpha_1\wedge\alpha_2\wedge(\beta-t_2^N\theta_N)=\pi^*\omega_{W_N}.
\]
Hence $\nu_\fa(\omega_{W_N})\leq N$, which proves the last assertion.
\end{proof}

\begin{remark}[Isomorphic kernels]\label{rem:kernels}
Whether a surjection onto $\fa$ kills $\omega_{W_N}$ depends on more than its kernel as an $\fa$-module. Suppose $\dim\fa\geq4$, and compare \eqref{eq:extremal} with the extension obtained by replacing $[e_2,e_3]=u_1$ by $[e_2,e_4]=u_1$ and keeping the other brackets. The two abelian kernels are isomorphic as $\fa$-modules, so their homology agrees in every degree. In the second extension, $e_1,e_2,e_3$ span an abelian subalgebra, on which every coboundary has coefficients in $(t_1,t_2)W_N$, whereas the restriction of $\omega_{W_N}$ has coefficient $1$. Hence only the first extension kills $\omega_{W_N}$.
\end{remark}

\section{Eight polynomial generators}\label{sec:fields}

We now construct, for each even $N\geq2$, a foliation with a point leaf at which the isotropy class maps to the class $\omega_{W_N}$ of Section~\ref{sec:rankbound}. The construction starts from a vector field $E$ in the variables $(x,y,a,b)$ and its cubic first integral $d$:
\[
d=pb-qa,\qquad p=x^2,\quad q=y^2,\qquad E=p\,\partial_a+q\,\partial_b,\qquad E(d)=0.
\]
We use two copies of this pair; the two vector fields $E_1,E_2$ will act on the syzygies as the two variables $t_1,t_2$ of the Koszul complex in Section~\ref{sec:rankbound}.

\subsection{The fields and their Jacobiator}\label{ss:fields}
Fix an even integer $N\geq2$. In \eqref{eq:VP} and \eqref{eq:VPid} we write $u=pb$ and $v=qa$, and we put $h_m(u,v)=\sum_{j=0}^mu^jv^{m-j}$. Define
\begin{equation}\label{eq:VP}
V=h_{N-1}(u,v),\qquad P=\frac{h_N(u,v)-(u-v)^N}{(N+1)pq}.
\end{equation}
Since $N$ is even, the monomials $u^N$ and $v^N$ cancel in the numerator of $P$; the numerator is therefore divisible by $uv=pqab$, and $P$ is a polynomial (with rational coefficients). We have
\begin{equation}\label{eq:VPid}
dV=p^Nb^N-q^Na^N,\qquad EP=V.
\end{equation}
The first identity is $(u-v)h_{N-1}(u,v)=u^N-v^N$, and the second follows from $Eu=Ev=pq$ and $(\partial_u+\partial_v)h_N=(N+1)h_{N-1}$.

On $\R^{11}$ take coordinates $(x_i,y_i,a_i,b_i)_{i=1,2}$, $z$, $s_1$, $s_2$, and let $p_i,q_i,d_i,E_i,V_i,P_i$ denote the two copies of the functions and vector fields above. Let $H$ be the trivial vector bundle with frame $e_1,e_2,T,U,A_1,B_1,A_2,B_2$, and define the anchor by
\begin{equation}\label{eq:anchor}
\begin{aligned}
\rho(e_i)&=E_i, & \rho(T)&=z^2\partial_z+d_1P_1P_2\,\partial_{s_1},\\
\rho(A_i)&=p_i^N\partial_{s_i}, & \rho(U)&=d_1\partial_{s_1}+d_2\partial_{s_2},\\
\rho(B_i)&=q_i^N\partial_{s_i}.
\end{aligned}
\end{equation}
Put $R_i=b_i^NA_i-a_i^NB_i$; by \eqref{eq:VPid}, $\rho(R_i)=d_iV_i\,\partial_{s_i}$. Define a bracket $b$ by declaring that, up to skew-symmetry, the only nonzero brackets of frame elements are
\begin{equation}\label{eq:brackets}
[e_1,T]_b=P_2R_1,\qquad[e_2,T]_b=P_1(V_2U-R_2),
\end{equation}
and extend it to $H$ by the Leibniz rule. The anchors of the right-hand sides of \eqref{eq:brackets} are $d_1V_1P_2\,\partial_{s_1}$ and $d_1P_1V_2\,\partial_{s_1}$, which are $[E_1,\rho(T)]$ and $[E_2,\rho(T)]$ by \eqref{eq:VPid}; all other pairs of anchors commute. Hence the $C^\infty$-module $\cF_N$ generated by the eight vector fields \eqref{eq:anchor} is involutive, and $\rho$ intertwines $b$ with the bracket of vector fields.

Let $D_i$ denote the operator that applies $E_i$ to the coefficients of a section written in the frame $U,A_1,B_1,A_2,B_2$. The anchors of these five frame elements annihilate all coefficients occurring in \eqref{eq:brackets}, so, up to permutation, the only frame triple with a possibly nonzero Jacobiator is $(e_1,e_2,T)$, and
\begin{equation}\label{eq:jacobiator}
J_b(e_1,e_2,T)=D_1\bigl(P_1(V_2U-R_2)\bigr)-D_2(P_2R_1)=V_1V_2U-V_1R_2-V_2R_1=:S_N.
\end{equation}

\begin{lemma}\label{lem:minimal}
The origin is a point leaf of $\cF_N$, the eight vector fields \eqref{eq:anchor} form a minimal set of generators of the stalk at the origin, and the isotropy Lie algebra at the origin is abelian of dimension eight.
\end{lemma}

\begin{proof}
All eight fields vanish at $0$, so the origin is a point leaf. Let $R$ be the ring of smooth germs at $0$. Every syzygy has the form
\begin{equation}\label{eq:syzygy}
k=fU+\sum_{i=1}^2(g_iA_i+h_iB_i),\qquad d_if+p_i^Ng_i+q_i^Nh_i=0\quad(i=1,2).
\end{equation}
Indeed, the $\partial_{a_i}$-component of the anchor of a relation is $x_i^2$ times its $e_i$-coefficient, and its $\partial_z$-component is $z^2$ times its $T$-coefficient. Since $x_i^2$ and $z^2$ are nonzerodivisors in $R$, these coefficients vanish, and the $\partial_{s_i}$-components give \eqref{eq:syzygy}. Comparing the Taylor coefficients of $x_i^2b_i$ in \eqref{eq:syzygy} gives $f(0)=0$, and comparing those of $x_i^{2N}$ and $y_i^{2N}$ gives $g_i(0)=h_i(0)=0$. Thus $K\subseteq\fm H$, so the eight generators are minimal and $\fg=H/\fm H$. Both brackets in \eqref{eq:brackets} have coefficients that vanish at $0$, so $\fg$ is abelian.
\end{proof}

\subsection{The common annihilator}\label{ss:annihilator}
By \eqref{eq:syzygy}, the $U$-coefficient $f$ of a syzygy satisfies $d_if\in(p_i^N,q_i^N)$ for $i=1,2$. Accordingly, put
\[
B'=R/(p_1^N,q_1^N,p_2^N,q_2^N),\qquad L=\Ann_{B'}(d_1,d_2)=\ker\bigl(B'\xrightarrow{(d_1,d_2)}(B')^2\bigr).
\]
Then $k\mapsto f\bmod(p_1^N,q_1^N,p_2^N,q_2^N)$ defines a map $K\to L$. We compute $L/\fm L$; this avoids having to find generators of the full syzygy module $K$.

\begin{lemma}\label{lem:annihilator}
Let $C$ be the ring of germs at $0$ of smooth functions of $a_1,b_1,a_2,b_2,z,s_1,s_2$. Treat $p_i,q_i$ as independent variables and put
\[
B_0=C[p_1,q_1,p_2,q_2]/(p_1^N,q_1^N,p_2^N,q_2^N),\qquad L_0=\Ann_{B_0}(d_1,d_2).
\]
For one pair of variables put
\[
F_j=(pq)^jh_{N-1-j}(pb,qa)\quad(0\leq j<N),\qquad F_N=0.
\]
Then $L_0$ is a free $C$-module on the $N^2$ products $F_{1,j}F_{2,k}$ with $0\leq j,k<N$, where the first subscript denotes the pair. In each pair,
\begin{equation}\label{eq:shift}
pF_j=aF_{j+1},\qquad qF_j=bF_{j+1},\qquad EF_j=(N-j)F_{j+1}.
\end{equation}
\end{lemma}

\begin{proof}
Consider first a single truncated pair, graded by total degree in $p,q$. In degrees less than $N-1$, multiplication by $d$ is injective, since no truncation occurs in the product and $b$ is a nonzerodivisor on $C$. In degree $N-1+j$, with $0\leq j\leq N-1$, put $m=N-1-j$. A general element of this degree is $\sum_{\ell=0}^mc_\ell p^{j+\ell}q^{N-1-\ell}$ with $c_\ell\in C$, and multiplication by $d$ kills it exactly when
\[
ac_\ell=bc_{\ell-1}\qquad(1\leq\ell\leq m).
\]
In particular $a^mc_m=b^mc_0$. For $m>0$, the coordinate $a$ is a nonzerodivisor on $C$, and $b$ is a nonzerodivisor modulo $a^m$, as one sees by Taylor expansion in $a$ with smooth coefficients. Hence $c_0=a^mc$ and $c_\ell=a^{m-\ell}b^\ell c$ for a unique $c\in C$. For $m=0$ take $c=c_0$. Thus the kernel in this degree is free on $F_j$.

The same argument applies after adjoining the second truncated pair, since this is a finite free extension of $C$: computing the kernel of $d_1$ first, and then the kernel of $d_2$ on its coefficients, gives the product basis. The first two identities in \eqref{eq:shift} hold because the extra terms are killed by the truncation, and the third follows by differentiating $h_{N-1-j}$ as in \eqref{eq:VPid}.
\end{proof}

\begin{proposition}\label{prop:surjection}
Let $\alpha_1,\alpha_2,\beta\in\fg^*$ be dual to $e_1,e_2,T$ in the reduced frame. There is a surjection of $\fg$-modules
\[
\sigma\colon K/\fm K\twoheadrightarrow W_N=\R[t_1,t_2]/(t_1^N,t_2^N),\qquad\sigma(\overline{S_N})=1,
\]
where $e_i$ acts on $W_N$ by $t_i$ and the other six generators act trivially. Consequently $\sigma_*\kappa_0=\omega_{W_N}$.
\end{proposition}

\begin{proof}
Taylor expansion in $x_1,y_1,x_2,y_2$ with smooth coefficients identifies $B'$ with the polynomial ring over $C$ in these four variables, each truncated at exponent $2N$. The map $B_0\to B'$ sending $p_i,q_i$ to $x_i^2,y_i^2$ is finite and free, with basis the monomials in which each of the four variables has exponent at most one. By flat base change, $L=B'\otimes_{B_0}L_0$. Both residue fields are $\R$. If $\fm_C$ and $\fm_0$ denote the maximal ideals of $C$ and $B_0$, the first two identities in \eqref{eq:shift} show that $\fm_0L_0=\fm_CL_0$. Hence
\[
L/\fm L\cong L_0/\fm_0L_0=L_0/\fm_CL_0
\]
has exactly the product basis of Lemma~\ref{lem:annihilator}.

For $k$ as in \eqref{eq:syzygy}, the $U$-coefficient of $[e_i,k]_b$ is $E_if$. The derivations $E_i$ preserve the truncation ideal, both $d_j$ and the maximal ideal. The other six frame elements act on $f$ through their anchors, which are combinations of $\partial_z$ and $\partial_{s_i}$ with coefficients vanishing at the origin; these partial derivatives preserve $L$, so the six actions vanish on $L/\fm L$. The last identity in \eqref{eq:shift} now gives an isomorphism
\[
W_N\xrightarrow{\ \sim\ }L/\fm L,\qquad g\longmapsto g(E_1,E_2)\,[F_{1,0}F_{2,0}],
\]
because the coefficients $N-j$ are nonzero for $j<N$. Composing the map $K/\fm K\to L/\fm L$ with its inverse gives $\sigma$. The $U$-coefficient of $S_N$ is $V_1V_2=F_{1,0}F_{2,0}$, so $\sigma(\overline{S_N})$ is the cyclic generator $1$; in particular $\sigma$ is surjective. By \eqref{eq:jacobiator}, $\sigma_*j_b=\alpha_1\wedge\alpha_2\wedge\beta\otimes1$.
\end{proof}

\begin{proof}[Proof of Theorem~\ref{thm:B}, lower bound]
By Lemma~\ref{lem:minimal}, $\mu_0(\cF_N)=8$ and the isotropy Lie algebra $\fg$ is abelian. By Proposition~\ref{prop:surjection} and \eqref{eq:mainineq}, $r_0(\cF_N)\geq8+\nu_\fg(\omega_{W_N})$, and Theorem~\ref{thm:rankbound}, applied with $\fa=\fg$ and $s=N$, gives $\nu_\fg(\omega_{W_N})\geq N$. Hence $r_0(\cF_N)\geq8+N$. This bound applies to every smooth realization; it does not involve any of the choices (kernel bracket, coupling, comparison) of Section~\ref{sec:relative}.
\end{proof}

\section{An optimal enlargement by a coefficient extension}\label{sec:upper}

We now construct a Lie algebroid of rank $8+N$ that realizes $\cF_N$ on all of $\R^{11}$. The construction makes the connecting homomorphism of Proposition~\ref{prop:central} explicit, but the verification below is self-contained.

\begin{proof}[Proof of Theorem~\ref{thm:B}, upper bound]
In this section $\Omega=\ker(H\to\cF_N)$ denotes the sheaf of syzygies. The description \eqref{eq:syzygy} holds on every open set, since multiplication by $x_i^2$ or $z^2$ is injective on smooth functions; in particular $\Omega$ lies in the span of $U,A_i,B_i$. These five frame elements have zero brackets with each other, and their anchors annihilate all the coefficients in \eqref{eq:anchor}. So for $k\in\Omega$ and a frame element $h$, the bracket $[h,k]_b$ is obtained by applying $\rho(h)$ to the coefficients of $k$. Thus $\Omega$ is an abelian Lie algebra with a flat action of $\cF_N$. In the terminology of Section~\ref{sec:relative}, the kernel bracket is zero, so $Z=\Omega$, and the conditions of Theorem~\ref{thm:relative} on the quotient bracket and on the mixed brackets are satisfied.

Since syzygies have no components along $e_1,e_2,T$, the frame covectors dual to $e_1,e_2,T$ descend to $R$-linear forms on $\cF_N$. We denote them again by $\alpha_1,\alpha_2,\beta$; their reductions at $0$ are the forms of Proposition~\ref{prop:surjection}. They are closed, because the brackets \eqref{eq:brackets} have no components along $e_1,e_2,T$. By \eqref{eq:jacobiator}, the obstruction $o_3$ of Theorem~\ref{thm:relative} is represented by
\[
J=\alpha_1\wedge\alpha_2\wedge\beta\otimes S_N.
\]

We now make $J$ exact in a larger flat module. Put
\[
Q_2=N!\,(q_2^NA_2-p_2^NB_2)\in\Omega.
\]
Since the action preserves $\Omega$, all $D_2^jS_N$ lie in $\Omega$. The polynomial $V_2$ has degree $N-1$ in $(a_2,b_2)$, so $D_2^NV_2=0$, while $D_2^NR_2=Q_2$. Hence
\begin{equation}\label{eq:closing}
D_2^NS_N=-V_1Q_2=-D_1(P_1Q_2).
\end{equation}
Because of this identity, a finite extension suffices.

Let $V=\Omega\oplus\bigoplus_{j=0}^{N-1}C^\infty C_j$ as a sheaf of modules (not to be confused with the polynomials $V_1,V_2$), with inclusion $i\colon\Omega\to V$. Extend the action of $\cF_N$ on $\Omega$ to $V$ by the Leibniz rule and
\begin{equation}\label{eq:connection}
\nabla_XC_j=-\alpha_1(X)D_2^jS_N+\alpha_2(X)L_j,\qquad L_j=\begin{cases}C_{j+1},&0\leq j<N-1,\\ P_1Q_2,&j=N-1.\end{cases}
\end{equation}
This connection is flat. Since the anchors other than $E_1,E_2$ annihilate the coefficients in \eqref{eq:connection} and $\alpha_1,\alpha_2$ are closed, the only curvature component that can be nonzero on $C_j$ is the one for the pair $(E_1,E_2)$, which equals $\nabla_{E_1}L_j+D_2^{j+1}S_N$. For $j<N-1$ it vanishes by \eqref{eq:connection}, and for $j=N-1$ by \eqref{eq:closing}.

Let $P=V/\Omega$ (not to be confused with the polynomials $P_1,P_2$), and let $c_j$ be the image of $C_j$. The induced action on $P$ is the nilpotent shift $\nabla_Xc_j=\alpha_2(X)c_{j+1}$, with $c_N=0$. Put
\begin{equation}\label{eq:primitive}
\xi=\alpha_2\wedge\beta\otimes c_0,\qquad\tilde\xi=\alpha_2\wedge\beta\otimes C_0;\qquad d_P\xi=0,\qquad d_V\tilde\xi=-iJ.
\end{equation}
Thus $\partial[\xi]=-[J]$, which is condition \eqref{eq:connecting} of Proposition~\ref{prop:central}.

Explicitly, the bracket on the pushout $H\oplus_\Omega V$ is given, for $X=\rho(h)$ and $Y=\rho(h')$, by
\begin{equation}\label{eq:finalbracket}
[(h,v),(h',v')]=\bigl([h,h']_b,\ \nabla_Xv'-\nabla_Yv+\tilde\xi(X,Y)\bigr)\pmod{\{(k,-ik):k\in\Omega\}}.
\end{equation}
It is well defined because the graph $\{(k,-ik)\}$ is an ideal, by the definition of the action on $\Omega$. The Jacobi identities that involve an element of $V$ amount to the flatness of $\nabla$, and the remaining Jacobiator is $iJ+d_V\tilde\xi=0$ by \eqref{eq:primitive}. The splitting $V=\Omega\oplus\bigoplus_jC^\infty C_j$ identifies the pushout with the sections of the trivial bundle $H\oplus\R^N$ with frame $e_1,\dots,B_2,C_0,\dots,C_{N-1}$ and zero anchor on the new summand. In this frame, \eqref{eq:finalbracket} adds $C_0$ to $[e_2,T]_b$, gives the mixed brackets $[h,C_j]=\nabla_{\rho(h)}C_j$ of \eqref{eq:connection}, and leaves the other frame brackets unchanged; all structure functions are polynomial. At the origin the bracket reduces to the Lie algebra \eqref{eq:extremal}, with $u_j$ represented by $C_{j-1}$. Therefore all inequalities in \eqref{eq:mainineq} are equalities:
\[
r_0(\cF_N)-\mu_0(\cF_N)=\nu_\fg(\kappa_0)=\nu_\fg(\omega_{W_N})=N.
\]
This completes the proof of Theorem~\ref{thm:B}.
\end{proof}

\section{A compact smooth counterexample}\label{sec:A}

\begin{proof}[Proof of Theorem~\ref{thm:A}]
Choose a chart of $S^{11}$ around $o$ whose image contains the closed unit ball of $\R^{11}$, with $o$ corresponding to $0$. Let $(v_n)_{n\geq1}$ be unit vectors in $\R^{11}$ such that every tail $(v_n)_{n\geq n_0}$ is dense in $S^{10}$ (this is used only in Section~\ref{sec:stalk}), and set
\[
x_n=2^{-n}v_n,\qquad B_n=B(x_n,2^{-n-3}),\qquad N_n=2n\qquad(n\geq1).
\]
The ball $B_n$ lies in the shell $\tfrac78\,2^{-n}\leq|u|\leq\tfrac98\,2^{-n}$, so the closures of the balls $B_n$ are pairwise disjoint.

Let $X^{(n)}_1,\dots,X^{(n)}_8$ be the eight vector fields of Theorem~\ref{thm:B} with $N=N_n$, translated so that the origin moves to $x_n$, and let $c^{(n)k}_{ij}$ be the correspondingly translated structure functions from \eqref{eq:brackets}, so that $[X^{(n)}_i,X^{(n)}_j]=\sum_kc^{(n)k}_{ij}X^{(n)}_k$. Let $\chi_n\in C^\infty_c(B_n)$ be equal to $1$ near $x_n$, and put $f_n=\varepsilon_n\chi_n$ with $\varepsilon_n>0$ to be chosen. Dropping the index $n$, the rescaled fields $Y_i=fX_i$ satisfy
\begin{equation}\label{eq:rescaled}
[Y_i,Y_j]=\sum_kb^k_{ij}Y_k,\qquad b^k_{ij}=fc^k_{ij}+X_i(f)\delta^k_j-X_j(f)\delta^k_i.
\end{equation}
The coefficients $b^k_{ij}$ involve no division by $f$, so they are smooth with compact support in $B_n$. Both the fields $Y_i$ and the coefficients $b^k_{ij}$ are linear in $\varepsilon_n$, so we can choose $\varepsilon_n$ such that all their $C^n$ norms in the chart are at most $2^{-n}$.

For each $m$, the terms with $n\geq m$ have $C^m$ norm at most $2^{-n}$, so the sums $Y_i=\sum_nY^{(n)}_i$ and $b^k_{ij}=\sum_nb^{(n)k}_{ij}$ converge in every $C^m$ norm. Extended by zero outside the chart, they are smooth on $S^{11}$, and all their derivatives vanish at $o$. Since the supports are disjoint, \eqref{eq:rescaled} holds for the sums, so the eight vector fields $Y_i$ generate a singular foliation $\cF$ on $S^{11}$. Near $x_n$ we have $Y_i=\varepsilon_nX^{(n)}_i$ with $\varepsilon_n\neq0$, so near $x_n$ the foliation $\cF$ is a translate of $\cF_{2n}$, and Theorem~\ref{thm:B} gives
\begin{equation}\label{eq:unbounded}
\mu_{x_n}(\cF)=8,\qquad r_{x_n}(\cF)=8+2n.
\end{equation}

Suppose that $\cF$ had a realization $A$ on a neighborhood of $o$. The rank of $A$ is constant, say $r$, on a connected ball around $o$, and this ball contains $x_n$ for all large $n$. Restricting $A$ to a neighborhood of $x_n$ gives $r\geq r_{x_n}(\cF)=8+2n$ for all large $n$, which contradicts \eqref{eq:unbounded}.

Finally, let $\sum_ig_iY_i=0$ be a relation among the germs at $o$. For large $n$ the point $x_n$ lies in the domain of the $g_i$, and the minimality of the generators of $\cF_{2n}$ at its origin (Lemma~\ref{lem:minimal}) gives $g_i(x_n)=0$. By continuity $g_i(o)=0$, so the germs of the $Y_i$ at $o$ form a minimal set of generators of $\cF_o$.
\end{proof}

\begin{remark}[Pointwise spans]\label{rem:spans}
The pointwise span of $\cF$ is nevertheless the image of the anchor of a Lie algebroid of rank five. Before rescaling, at every point the vectors of $\cF_N$ span the same subspace as the five commuting vector fields
\[
E_1,\qquad E_2,\qquad z^2\partial_z,\qquad(p_1+q_1)\partial_{s_1},\qquad(p_2+q_2)\partial_{s_2},
\]
because the direction $\partial_{s_i}$ occurs exactly where $p_i+q_i>0$. Rescale these five fields by the same cut-off functions, using \eqref{eq:rescaled} with $c^k_{ij}=0$, and impose the same norm bounds on them and on their structure functions when choosing $\varepsilon_n$. Where $f_n\neq0$, the resulting bracket is obtained from the abelian action Lie algebroid by the change of frame $e_i\mapsto f_ne_i$; on the interior of the zero set of $f_n$ in $B_n$ it vanishes. By continuity the Jacobi identity holds everywhere, including at $o$, where all structure functions are flat. This Lie algebroid realizes the pointwise spans of $\cF$, which shows that the condition on sheaves of sections in the definition of a realization cannot be replaced by a condition on pointwise spans.
\end{remark}

\section{The stalk at the accumulation point}\label{sec:stalk}

In this section we look at the foliation $\cF$ of Theorem~\ref{thm:A} at the point $o$. Let $R=C^\infty_{S^{11},o}$, $F=\cF_o$, $\fm=\fm_o$ and $R_j=R/\fm^j$, and let $\Omega$ be the kernel of the cover $R^8\to F$ given by the eight generators. Although the realizing ranks of $\cF$ are unbounded near $o$, the stalk at $o$ cannot be distinguished, at any finite order, from that of a realizable foliation.

\begin{proposition}\label{prop:stalk}
The stalk $F$ is not finitely presented. Nevertheless the cover gives compatible equivalences
\[
R_j^8\xrightarrow{\ \sim\ }F\Lot_RR_j\quad\text{in }\cD(R_j)\qquad(j\geq1).
\]
The ordinary Lie--Rinehart reductions $F/\fm^jF$ have zero anchor and zero bracket. Both towers agree with those of a realizable smooth germ.
\end{proposition}

\begin{proof}
We first show that every entry of every element of $\Omega$ is flat at $o$. By the proof of Theorem~\ref{thm:A}, such an entry $g$ vanishes at $x_n$ for all large $n$. If $H_d$ were the first nonzero homogeneous term of the Taylor expansion of $g$ at $o$, then $0=2^{nd}g(x_n)=H_d(v_n)+O(2^{-n})$, so $H_d(v_n)\to0$. Since every tail of $(v_n)$ is dense in $S^{10}$, $H_d$ would vanish on $S^{10}$, a contradiction.

Let $u_1,\dots,u_{11}$ be the coordinates of the chart and $|u|^2=\sum_iu_i^2$. If $g$ is flat at $o$, then $g/|u|^2$, extended by $0$ at $o$, is again smooth and flat at $o$: every derivative of $g$ is $O(|u|^m)$ for all $m$, while derivatives of order $a$ of $|u|^{-2}$ are $O(|u|^{-2-a})$. Dividing an element of $\Omega$ by $|u|^2$ therefore gives an element of $R^8$, which is again a relation by continuity. Since $|u|^2=\sum_iu_i\cdot u_i$, it follows that $\Omega=\fm\Omega$. On the other hand $\Omega\neq0$. To see this, choose nonzero bump functions supported in the annuli
\[
\tfrac58\,2^{-n}<|u|<\tfrac34\,2^{-n},
\]
which lie between consecutive balls, and add them after scaling their $C^n$ norms below $2^{-n}$. The resulting germ vanishes on the supports of all $Y_i$, so its product with any basis vector of $R^8$ lies in $\Omega$. By Nakayama's lemma $\Omega$ is not finitely generated, and by Schanuel's lemma $F$ is not finitely presented.

By Hadamard's lemma, applied successively on coordinate hyperplanes, $u_1,\dots,u_{11}$ is a regular sequence in $R$, so the Koszul complex resolves $\R=R/\fm$. After tensoring with $\Omega$, the differential is contraction with $u$, and
\[
w\longmapsto\frac{\sum_iu_i\,e_i\wedge w}{|u|^2}
\]
is a contracting homotopy: it is well defined on the whole complex by the division argument above, and the contraction--wedge identity shows that it contracts the complex. Hence $\Omega\Lot_R\R=0$. Since $R_j$ has a finite filtration by the powers of $\fm$ whose quotients are finite direct sums of copies of $\R$, also $\Omega\Lot_RR_j=0$. Applying $-\Lot_RR_j$ to $0\to\Omega\to R^8\to F\to0$ gives the compatible equivalences.

The fields $Y_i$ and the structure functions in \eqref{eq:rescaled} are flat at $o$, so the anchor and the bracket of $F/\fm^jF$ vanish. For comparison, consider the eight commuting vector fields $\varphi(u_9)\partial_{u_i}$, $1\leq i\leq8$, where $\varphi(t)=\exp(-1/t^2)$ for $t\neq0$ and $\varphi(0)=0$. They are linearly independent on the dense open set where $u_9\neq0$, so they generate a free module, which is realized by the corresponding abelian action Lie algebroid. With the evident frames, its derived and ordinary reductions modulo $\fm^j$ are the same as those of $F$.
\end{proof}

Thus the obstruction to realizing $\cF$ near $o$ is not visible in the stalk at $o$ at any finite order; in particular $\Tor^R_1(F,\R)=0$, so the isotropy class $\kappa_o$ lies in a zero group. The obstruction comes instead from the point leaves $x_n$, where the dimension needed to kill the isotropy class grows without bound.

\bibliographystyle{amsalpha}
\bibliography{paper1/SingularFoliation-ref}

\end{document}